\documentclass[reqno]{amsart}
\usepackage{amssymb,latexsym,amsmath,amsthm,enumerate,amsbsy}
\usepackage{framed,color,graphicx}
\usepackage{cite}
\usepackage[all]{xy}
\usepackage{tikz}

\usepackage{enumitem}

\usepackage{mathrsfs}

\usetikzlibrary{shapes, positioning, calc, fit}

\usetikzlibrary{shadows, shadings, calc}

\makeatletter
\@namedef{subjclassname@2020}{\textup{2020} Mathematics Subject Classification}
\makeatother

\usetikzlibrary{positioning,decorations.pathreplacing,patterns,decorations.pathmorphing}
\tikzset{%
element/.style={draw, shape=circle, fill=white, inner sep=1.4pt}
}

\DeclareSymbolFont{bbold}{U}{bbold}{m}{n}
\DeclareSymbolFontAlphabet{\mathbbold}{bbold}

\theoremstyle{plain}
\newtheorem{theorem}{Theorem}[section]
\newtheorem{lemma}[theorem]{Lemma}
\newtheorem{corollary}[theorem]{Corollary}
\newtheorem{proposition}[theorem]{Proposition}

\theoremstyle{definition}

\newcommand{\B}{\mathbf B}

\DeclareMathOperator{\Var}{V}

\newcommand{\bell}{\boldsymbol{\ell}}

\newcommand{\bp}{\mathbf{p}}
\newcommand{\bq}{\mathbf{q}}
\newcommand{\br}{\mathbf{r}}
\newcommand{\bs}{\mathbf{s}}
\newcommand{\bt}{\mathbf{t}}
\newcommand{\bu}{\mathbf{u}}
\newcommand{\bv}{\mathbf{v}}
\newcommand{\bw}{\mathbf{w}}

\usepackage{booktabs}
\usepackage[hidelinks]{hyperref}
\hypersetup{pdftitle={A six-element counterexample to preservation of nonfinite basability under zero adjunction}}

\newcommand{\AI}{\mathsf{AI}}
\newcommand{\CAI}{\mathsf{CAI}}

\begin{document}

\title[A nonfinitely based ai-semiring]
{A nonfinitely based additively idempotent semiring whose zero extension is finitely based}

\author{Feifan Ding}
\address{School of Mathematics, Northwest University, Xi'an, 710127, Shaanxi, P.R. China}
\email{feifanding@yeah.net}


\begin{abstract}
We construct a six-element commutative additively idempotent semiring
$\B$ that is nonfinitely based and whose zero extension $\B^0$ is finitely based.
This provides the first known example of an additively idempotent semiring that is
nonfinitely based, while its zero extension is finitely based.
\end{abstract}

\maketitle

\section{Introduction}\label{sec:intro}

An \emph{additively idempotent semiring} (or \emph{ai-semiring} for short) is an
algebra $(S,+,\cdot)$ equipped with two binary operations $+$ and $\cdot$ satisfying
the following axioms:
\begin{itemize}
\item the additive reduct $(S,+)$ forms a commutative idempotent semigroup;

\item the multiplicative reduct $(S,\cdot)$ forms a semigroup;

\item the distributive laws hold:
\[
x(y+z)\approx xy+xz,~\text{and}~(x+y)z\approx xz+yz.
\]
\end{itemize}
Such algebras are also known as \emph{semilattice-ordered semigroups}. It is easy to
see that the class of all ai-semirings forms a variety; we denote it by $\AI$. We
write $\CAI$ for the subvariety of commutative ai-semirings, that is, for the members
of $\AI$ satisfying $xy\approx yx$.

On an ai-semiring $S$, the relation $\leq_S$ given by $a\leq_S b$ if and only if
$a+b=b$ is a partial order compatible with both operations. In the sequel, the order
on an ai-semiring always means this relation.

By a \emph{variety} we mean a class of ai-semirings that is closed under taking
subalgebras, homomorphic images and direct products. It is well known (Birkhoff's
theorem) that a class of ai-semirings is a variety if and only if it is an equational
class, that is, it can be defined by some set of identities. If $\Sigma$ is a set of
identities defining a variety $\mathcal{V}$, then $\Sigma$ is called an
\emph{equational basis} of $\mathcal{V}$. A variety $\mathcal{V}$ is said to be
\emph{finitely based} if there exists a finite set $\Sigma$ of identities holding in
$\mathcal{V}$ that defines $\mathcal{V}$; in other words, if every identity satisfied
in all members of $\mathcal{V}$ can be derived from $\Sigma$. Otherwise, $\mathcal{V}$
is said to be \emph{nonfinitely based}. An ai-semiring $S$ is said to be finitely
based or nonfinitely based according as the variety $\Var(S)$ generated by $S$ is.

For background on the finite basis problem for finite ai-semirings, see
\cite{do,dolinka,jrz,Volkov,gv2501} and the studies of order four in
\cite{rlzc,yrzs,rlyc}.

Let $S$ be an ai-semiring. Adjoining a new element $0$ and setting
\[
a+0=0+a=a,\qquad a0=0a=0\qquad(a\in S\cup\{0\}),
\]
the operations on $S$ being retained, yields an ai-semiring $S^0$, called the
\emph{zero extension} of $S$. The element $0$ is simultaneously the least element with
respect to addition and the multiplicative zero. For work on zero extensions
of ai-semirings and their generated varieties, see~\cite{wrz,zw,GRZ}.

The construction does not preserve the finite basis property. A finitely based
ai-semiring may have a nonfinitely based zero extension: a four-element example was
constructed in~\cite{zw}, and the smallest example is the three-element algebra
$S_{53}$, whose zero extension is nonfinitely based~\cite{YR}. In the opposite
direction, a nonfinitely based ai-semiring need not have a nonfinitely based zero
extension.

We now introduce the algebra $\B$ that serves as our example. Its universe is
$\{c,a,w,b,v,\infty\}$; addition is the join with respect to the order
\[
c<a<w<\infty,\qquad b<\infty,\qquad v<\infty,
\]
in which $b$ and $v$ are incomparable with $c,a,w$. Its multiplication table is given
in Table~\ref{tab:multiplication}.

\begin{table}[ht]
\centering
\caption{Multiplication in $\B$.}\label{tab:multiplication}
\begin{tabular}{c@{\qquad}cccccc}
\toprule
$\cdot$ & $c$ & $a$ & $w$ & $b$ & $v$ & $\infty$\\
\midrule
$c$ & $w$ & $w$ & $\infty$ & $v$ & $\infty$ & $\infty$\\
$a$ & $w$ & $\infty$ & $\infty$ & $\infty$ & $\infty$ & $\infty$\\
$w$ & $\infty$ & $\infty$ & $\infty$ & $\infty$ & $\infty$ & $\infty$\\
$b$ & $v$ & $\infty$ & $\infty$ & $\infty$ & $\infty$ & $\infty$\\
$v$ & $\infty$ & $\infty$ & $\infty$ & $\infty$ & $\infty$ & $\infty$\\
$\infty$ & $\infty$ & $\infty$ & $\infty$ & $\infty$ & $\infty$ & $\infty$\\
\bottomrule
\end{tabular}
\end{table}

\begin{theorem}\label{thm:main}
The six-element commutative ai-semiring $\B$ is nonfinitely based, while its zero
extension $\B^0$ is finitely based. Moreover, $\Var(\B^0)$ is the ai-semiring variety
determined by the identities
\begin{align}
  xy&\approx yx, \label{eq:comm}\\
  x^2yz&\approx xyz, \label{eq:word}\\
  xyz+x^2y&\approx x^2y, \label{eq:long}\\
  x+x^2&\approx x^2, \label{eq:power}\\
  xy+x^2+y^2&\approx x^2+y^2. \label{eq:quadratic}
\end{align}
\end{theorem}

\section{Preliminaries}\label{sec:prelim}

Throughout the paper, $X$ denotes a countably infinite set of variables. The free
commutative semigroup $X_c^+$ on $X$ consists of the \emph{monomials}, written
multiplicatively; thus $x^2$ abbreviates $xx$, and two monomials differing only in
the order of their letters are considered equal. A \emph{polynomial} in the variables
from $X$ is a finite nonempty set of monomials. Such a polynomial is written as a
formal sum, so that $\bw=\bu_1+\cdots+\bu_n$ is the polynomial with summands
$\bu_1,\ldots,\bu_n$; the summands are unordered, and repeated occurrences coincide.
The polynomials form the free commutative ai-semiring $P_f(X_c^+)$ over $X$~\cite{kp}.
Since all ai-semirings considered below are commutative and every basis exhibited
contains $xy\approx yx$, each term may be replaced by an equivalent polynomial. We
therefore work with polynomials only. We use bold symbols such as $\bu,\bv,\bw$ for
words and polynomials denoted by a single symbol. Variables $x,y,z,\ldots$ and
explicit words such as $xy$ and $x^2y$ are written in italics.

For a monomial $\bu$, the \emph{length} $\ell(\bu)$ is the number of its letters and the
\emph{content} $c(\bu)$ is the set of variables occurring in $\bu$. A monomial is
called a \emph{singleton} if $\ell(\bu)=1$, \emph{quadratic} if $\ell(\bu)=2$, a
\emph{square} if it has the form $x^2$, and \emph{long} if $\ell(\bu)\geq3$. The content
of a polynomial $\mathbf{P}$ is $c(\mathbf{P})=\bigcup_{\br\in\mathbf{P}}c(\br)$.

An \emph{identity} is a formal equality $\bu\approx\bv$ between polynomials. A
\emph{substitution} is an endomorphism of $P_f(X_c^+)$; it is determined by arbitrary
polynomials assigned to the variables. An ai-semiring $S$ \emph{satisfies}
$\bu\approx\bv$ if $\varphi(\bu)=\varphi(\bv)$ for every homomorphism
$\varphi\colon P_f(X_c^+)\to S$, and it satisfies a set $\Sigma$ of identities if it
satisfies every identity in $\Sigma$. An identity is \emph{derivable} from $\Sigma$ if
it can be obtained from identities in $\Sigma$ by finitely many applications of the
rules of equational logic.

The following description of derivations is due to Dolinka~\cite[Lemma 2]{do}; it is a
special case of the universal-algebraic result stated
in~\cite[Exercise II.14.11]{bs}.
\begin{lemma}\label{lem:derivation}
Fix a set $\Sigma$ of identities and a nontrivial identity $\bu\approx\bv$.
The identity $\bu\approx\bv$ is derivable from $\Sigma$ exactly when there exists a
finite sequence $\bt_1,\ldots,\bt_n$ of polynomials satisfying $\bu=\bt_1$ and
$\bv=\bt_n$ with the following property: for each $1\leq i<n$ there are polynomials
$\bp_i,\bq_i,\br_i,\bs_i,\bs_i'$ and a substitution $\varphi_i$ for which
\[
\bt_i=\bp_i\varphi_i(\bs_i)\bq_i+\br_i,\qquad
\bt_{i+1}=\bp_i\varphi_i(\bs_i')\bq_i+\br_i,
\]
where either $\bs_i\approx\bs_i'$ or $\bs_i'\approx\bs_i$ belongs to $\Sigma$, the
words $\bp_i$ and $\bq_i$ may be empty, and $\br_i$ may be the empty sum.
\end{lemma}

Since a finite set of identities contains only finitely many variables, the following
consequence, to be used at the end of Section~\ref{sec:nfb}, is immediate.
\begin{corollary}\label{cor:var}
If an ai-semiring variety $\mathcal{V}$ is finitely based, then there is an integer
$k$ such that $\mathcal{V}$ is defined by identities involving at most $k$ variables.
Consequently, a variety for which no such integer exists is nonfinitely based.
\end{corollary}

\begin{proof}
Take a finite basis of $\mathcal{V}$ and let $k$ be the number of variables occurring
in it.
\end{proof}

An \emph{inequality} $\bu\preceq\bv$ abbreviates the identity $\bv\approx\bv+\bu$;
this notation goes back to Volkov~\cite{volkov2024}. We refer to $\bu$ as the
\emph{lower side} and to $\bv$ as the \emph{upper side} of the inequality. An
ai-semiring $S$ satisfies $\bu\preceq\bv$ precisely when
$\varphi(\bu)\leq_S\varphi(\bv)$ for every homomorphism
$\varphi\colon P_f(X_c^+)\to S$. Hence an identity $\bu\approx\bv$ is equivalent to
the pair of inequalities $\bu\preceq\bv$ and $\bv\preceq\bu$. If
$\bu=\bu_1+\cdots+\bu_k$ and $\bv=\bv_1+\cdots+\bv_\ell$ are the decompositions into
summands, then $\bu\approx\bv$ is equivalent to the inequalities $\bu_i\preceq\bv$ and
$\bv_j\preceq\bu$ ($1\leq i\leq k$, $1\leq j\leq\ell$). Every identity is therefore
equivalent to a set of inequalities with a monomial as lower side, and it suffices to
consider inequalities of this form. If $S$ satisfies $\bq\preceq\bu$, we say that
$\bq$ is \emph{absorbed} by $\bu$ in $S$.

Following Wu, Ren and Zhao~\cite{wrz}, for a polynomial $\bu$ and a monomial
$\bq$ we define
\[
D_{\bq}(\bu)=\{\br\in\bu\mid c(\br)\subseteq c(\bq)\}.
\]
Whenever $D_{\bq}(\bu)$ is nonempty, we also write $D_{\bq}(\bu)$ for the
formal sum of its elements.

\begin{lemma}[{\cite[Proposition~1.5]{wrz}}]\label{lem:local}
Let $S$ be a commutative ai-semiring, $\bq$ a monomial and $\bu$ a polynomial. Then
$S^0\models\bq\preceq\bu$ if and only if $D_{\bq}(\bu)\ne\varnothing$
and $S\models\bq\preceq D_{\bq}(\bu)$.
\end{lemma}

\begin{proof}
For necessity, set all variables outside $c(\bq)$ to the new zero and vary the
values in $S$ assigned to the variables of $\bq$. Only the summands in
$D_{\bq}(\bu)$ survive, and $\bq$ takes a value in $S$. If $D_{\bq}(\bu)$ were
empty, $\bu$ would take the value $0$, contradicting $\bq\preceq\bu$.
Thus $D_{\bq}(\bu)$ is nonempty and $S\models\bq\preceq D_{\bq}(\bu)$.
For sufficiency, an assignment in $S^0$ that gives zero to a variable of $\bq$
makes the left-hand word zero. Under any other assignment, $\bq$ and
$D_{\bq}(\bu)$ are evaluated in $S$, and the value of $D_{\bq}(\bu)$ lies below
that of $\bu$.
\end{proof}

Finally, with a polynomial $\mathbf{P}$ we associate the graph $\Gamma(\mathbf{P})$ whose vertex set
consists of the variables occurring in a quadratic summand of $\mathbf{P}$, in which distinct
variables $x$ and $y$ are adjacent whenever $xy$ is a summand of $\mathbf{P}$, and in which $x$
carries a loop whenever $x^2$ is a summand of $\mathbf{P}$. Thus $\Gamma(\mathbf{P})$ is a simple graph
with loops allowed. A \emph{homomorphism} from a graph $G$ into $\Gamma(\mathbf{P})$ is a map
of vertex sets that preserves edges and loops.

\section{Nonfinite basability of \texorpdfstring{$\B$}{B}}\label{sec:nfb}

In this section we prove that the six-element ai-semiring $\B$ introduced in
Section~\ref{sec:intro} is nonfinitely based; its multiplication table is
Table~\ref{tab:multiplication}.

\begin{lemma}\label{lem:semiring}
The algebra $\B$ belongs to $\CAI$. Every product of at least
three elements is $\infty$.
\end{lemma}

\begin{proof}
Every product belongs to $\{w,v,\infty\}$, and each element of this
set multiplies with every element to give $\infty$. This proves
associativity and the claim about longer products. The multiplication
maps are order-preserving, as one checks on the chain
$c<a<w<\infty$. For an incomparable pair, the join is $\infty$.
If both images under multiplication by the same element lie below
$\infty$, the multiplier is $c$, and the pair is $\{c,b\}$ or
$\{a,b\}$. The images are then $w,v$, whose join is $\infty$.
Each multiplication map therefore preserves joins.
\end{proof}

We use the odd-cycle argument of Ma and Yue~\cite[Subsection~4.4.1]{MY}.
For odd $n\geq 3$, take distinct variables $x,y,z_1,\ldots,z_n$ and put
\[
 \mathbf{P}_n=xy+\sum_{i=1}^n z_i z_{i+1},\qquad z_{n+1}=z_1.
\]
The graph of the quadratic summands of $\mathbf{P}_n$ consists of an
$n$-cycle and the separate edge $\{x,y\}$.

\begin{lemma}\label{lem:cycle}
For every odd $n\geq 3$, the absorption $x\preceq\mathbf{P}_n$ holds in $\B$.
Every word of length at least two absorbed by $\mathbf{P}_n$ in $\B$
is already a summand of $\mathbf{P}_n$.
\end{lemma}

\begin{proof}
Every summand of $\mathbf{P}_n$ takes a value in $\{w,v,\infty\}$.
If their sum is below $\infty$, they all take the same value.
If the common value is $w$, then $xy$ evaluates to $w$,
so the value of $x$ lies in $\{c,a\}$, both of which are below $w$.
If the common value is $v$, every cycle edge has one endpoint
valued $b$ and one endpoint valued $c$. This would
give a proper two-coloring of an odd cycle. It follows that
the value of $x$ is always below that of $\mathbf{P}_n$.

Assigning every variable the value $c$ makes $\mathbf{P}_n$ evaluate to $w$ and
every word of length at least three evaluate to $\infty$.
For a quadratic word $\bu$ absent from $\mathbf{P}_n$, assign $a$ to the
variables of $\bu$ and $c$ to all other variables. Then $\bu$ evaluates to $a^2$
under this assignment. Since $\mathbf{P}_n$ has no loop and contains
no copy of $\bu$, each of its summands has a factor valued $c$.
Every such summand takes value $w$, whereas $\bu$ takes value
$\infty$. This rules out all absent quadratic words.
\end{proof}

\begin{lemma}\label{lem:substitution}
Let $k<n$ with $n$ odd, and let $\mathbf{R}\approx\mathbf{T}$ be an identity of $\B$
in at most $k$ variables, written as an identity of polynomials.
Suppose that a substitution $\sigma$ of nonempty polynomials for
variables makes every summand of $\sigma(\mathbf{R})$ a summand of $\mathbf{P}_n$.
Then $\sigma(\mathbf{T})$ has no singleton summands.
\end{lemma}

\begin{proof}
Assume that $\sigma(\mathbf{T})$ contains a singleton. It comes from
a singleton summand $t$ of $\mathbf{T}$ such that $\sigma(t)$ contains a singleton.
Since $\sigma(\mathbf{R})$ contains only quadratics, $\mathbf{R}$ has degree at most
two. Each variable occurring in a quadratic of $\mathbf{R}$ has an image
consisting entirely of singletons. Each variable occurring as a
singleton of $\mathbf{R}$ has an image consisting entirely of quadratics.
In particular these two sets of variables are disjoint, and $t$
is outside the second set.

Form the graph on the variables occurring in the quadratics of $\mathbf{R}$,
with an edge for each quadratic and a loop for each square.
Choosing one letter from the image of each vertex under $\sigma$
defines a homomorphism to the graph of $\mathbf{P}_n$: every product of
chosen letters on a source edge is a summand of $\sigma(\mathbf{R})$.
A loop or an odd cycle in the source graph would map to an odd
closed walk of length at most $k$ in the graph of $\mathbf{P}_n$.
Every odd closed walk contains an odd cycle of at most its length,
and the shortest odd cycle in the target has length $n$.
Thus the source graph is bipartite.

Assign the values $c,b$ to its two color classes, the value $v$
to the singleton variables of $\mathbf{R}$, and the value $c$ to variables
absent from $\mathbf{R}$. All summands of $\mathbf{R}$ evaluate to $v$, since
$cb=v$. The variable $t$ takes value $c$ or $b$, neither of
which is below $v$. As $t$ is a summand of $\mathbf{T}$, this assignment
contradicts the validity of $\mathbf{R}\approx\mathbf{T}$.
\end{proof}

\begin{proposition}\label{prop:nfb}
The algebra $\B$ admits no identity basis with a fixed bound on
the number of variables.
\end{proposition}

\begin{proof}
Suppose a basis with at most $k$ variables per identity exists.
Choose an odd $n>k$ with $n\geq 3$. Consider a derivation of
$\mathbf{P}_n\approx\mathbf{P}_n+x$ from the basis, written in the form of
Lemma~\ref{lem:derivation}, and expand every intermediate
term as a commutative polynomial. Every intermediate polynomial is
equal to $\mathbf{P}_n$ in $\B$, so every one of its summands is absorbed
by $\mathbf{P}_n$ in $\B$. By Lemma~\ref{lem:cycle}, the first summand to
appear outside $\mathbf{P}_n$ must be a singleton.

In the step introducing that singleton, let $\mathbf{R}\approx\mathbf{T}$ be the
identity used, with $\mathbf{R}$ the side being replaced, and let $\sigma$
be the substitution. After distributing a one-hole term context,
the contribution of the hole is a sum of expressions of the form
$\bell\,\sigma(\mathbf{R})\,\br$, with the corresponding expressions
$\bell\,\sigma(\mathbf{T})\,\br$ after replacement. Here $\bell,\br$ are
monomial factors that can be absent. This form follows by induction
on the context, distributing each multiplication over addition.
A contribution that produces the new singleton has both factors
absent, since every substituted monomial has positive length.
Thus every summand of $\sigma(\mathbf{R})$ is present in the preceding
polynomial and belongs to $\mathbf{P}_n$, whereas $\sigma(\mathbf{T})$ contains
a singleton. This contradicts Lemma~\ref{lem:substitution}.
\end{proof}

By Corollary~\ref{cor:var}, Proposition~\ref{prop:nfb} shows that $\B$ is nonfinitely based.

\section{A finite basis for \texorpdfstring{$\B^0$}{B0}}\label{sec:fb}

In this section we show that the zero extension $\B^0$ is finitely based,
by proving that the identities \eqref{eq:comm}--\eqref{eq:quadratic}
form an equational basis of $\Var(\B^0)$ relative to $\AI$.

Recall that a monomial is long if its length is at least three.
In $\B^0$ a long word evaluates to the new $0$ if one of its
variables takes value $0$, and to $\infty$ otherwise.
This verifies $x^2yz\approx xyz$ and $xyz\preceq x^2y$.
The multiplication table gives $x\preceq x^2$ and
$xy\preceq x^2+y^2$ on $\B$: all squares other than $c^2$
equal $\infty$, and at $x=y=c$ the two sides of the latter
absorption have the same value. Both inequalities also hold
when an argument is the new zero. Thus $\B^0$ satisfies
\eqref{eq:comm}--\eqref{eq:quadratic}.

\begin{lemma}\label{lem:long}
The identities \eqref{eq:comm}--\eqref{eq:power}, together with $\AI$, imply
$\bq\preceq\br$ whenever $\br$ is long and
$c(\br)\subseteq c(\bq)$.
\end{lemma}

\begin{proof}
The word identities \eqref{eq:comm} and \eqref{eq:word} identify any two long words
with the same content. Indeed, for a word of length greater than
three, a repeated letter can be reduced by one occurrence using
$x^2yz\approx xyz$. This leads to a square-free word or to a word of
length three. The only ambiguity up to commutativity occurs for
content $\{x,y\}$, where the two possibilities $x^2y$ and $xy^2$
both follow by reducing $x^2y^2$.

Suppose that $\bq$ is long and that $c(\br)\subsetneq c(\bq)$.
If $c(\br)$ contains at least two letters, choose one occurrence
of each of them in $\bq$. Split these chosen letters into nonempty
words $\mathbf{L},\mathbf{M}$, and let $\mathbf{N}$ be the nonempty word of remaining letters.
The absorption $xyz\preceq x^2y$ gives
$\bq=\mathbf{LMN}\preceq\mathbf{L}^2\mathbf{M}$,
with $\mathbf{L}^2\mathbf{M}\approx\br$ by the equal-content argument.
If instead $c(\br)=\{s\}$, factor $\bq=s\mathbf{MN}$ with $\mathbf{M},\mathbf{N}$ nonempty.
The same absorption gives $s\mathbf{MN}\preceq s^2\mathbf{M}\preceq s^3$,
where the second instance identifies $y$ with $x$.
Then $s^3\approx\br$. When $\bq$ is short, $x\preceq x^2$ gives
$\bq\preceq\bq^2\preceq\bq^4$, and $\bq^4$ is long with the same
content as $\bq$.
\end{proof}

\begin{proof}[Proof of the finite basis assertion of Theorem~\ref{thm:main}]
To check that the proposed basis for $\B^0$ is complete,
let $\bq\preceq\bu$ be an arbitrary valid word absorption. Lemma~\ref{lem:local} gives
$D_{\bq}(\bu)\ne\varnothing$ and $\B\models\bq\preceq D_{\bq}(\bu)$.
If $D_{\bq}(\bu)$ contains a long word $\br$, then Lemma~\ref{lem:long}
and $\br\preceq D_{\bq}(\bu)$ yield $\bq\preceq D_{\bq}(\bu)$.

Otherwise all words in $D_{\bq}(\bu)$ have length at most two.
Assigning $c$ to every variable of $\bq$ gives a value at most $w$
for $D_{\bq}(\bu)$, so $\bq$ has length at most two. There are three cases
up to renaming and commutativity.
\begin{enumerate}
\item If $\bq=x$, then $D_{\bq}(\bu)$ contains $x$ or $x^2$.
The identity $x\preceq x^2$ suffices.
\item If $\bq=x^2$, then $D_{\bq}(\bu)$ must contain $x^2$, since $x=c$
separates $x^2$ from the only other possible summand $x$.
\item If $\bq=xy$ with distinct $x,y$ and $D_{\bq}(\bu)$ omits $xy$,
then $D_{\bq}(\bu)$ contains both squares. Indeed, if $y^2$ is also
absent, assign $x=c,y=w$. The value of $xy$ is $\infty$,
whereas every possible summand of $D_{\bq}(\bu)$, namely $x,y,x^2$,
has value at most $w$. Interchanging $x$ and $y$ shows that
$x^2$ is required as well. Now \eqref{eq:quadratic} gives
$xy\preceq D_{\bq}(\bu)$.
\end{enumerate}
Thus the proposed basis derives $\bq\preceq D_{\bq}(\bu)$ and hence
$\bq\preceq\bu$ in every case. The reduction of identities to
word absorptions proves the assertion.
\end{proof}

Lemma~\ref{lem:semiring} shows that $\B$ is a commutative ai-semiring,
Proposition~\ref{prop:nfb} together with Corollary~\ref{cor:var} shows that $\B$ is nonfinitely based,
and the argument above shows that $\B^0$ is finitely based with the basis
\eqref{eq:comm}--\eqref{eq:quadratic}. This completes the proof of Theorem~\ref{thm:main}.

\end{document}